\documentclass[a4paper,leqno,12pt]{article}
\usepackage[OT2,T1]{fontenc}
\usepackage[utf8]{inputenc}
\usepackage{amsmath,amssymb,mathtools,a4wide}
\usepackage{enumerate}
\usepackage{microtype}
\usepackage{needspace}
\usepackage[hidelinks]{hyperref}
\usepackage[backend=biber,isbn=false,maxbibnames=10,giveninits=true,doi=false,url=false,sorting=nyt]{biblatex}
\AtEveryBibitem{\ifentrytype{article}{\clearfield{eprint}}{}}
\DeclareFieldFormat{url}{\newline\url{#1}}
\AtEveryBibitem{\ifentrytype{misc}{%
  \iftoggle{bbx:url}{\raggedright\renewbibmacro*{finentry}{\finentry\par}}{}%
}{}}
\DeclareFieldFormat[misc]{url}{\newline{\footnotesize\Urlmuskip=0mu\relax\url{#1}}}

\newcommand{\sourcelink}[1]{%
  \ifdefined\stackstag
    \href{https://stacks.math.columbia.edu/tag/\stackstag}{#1}%
  \else
    \iffieldundef{doi}
      {\iffieldundef{url}{#1}{\href{\thefield{url}}{#1}}}
      {\href{https://doi.org/\thefield{doi}}{#1}}%
  \fi}
\DeclareFieldFormat{bibhyperref}{\sourcelink{#1}}
\DeclareFieldFormat{postnote}{\sourcelink{#1}}
\DeclareFieldFormat{title}{\sourcelink{\mkbibemph{#1}}}
\DeclareFieldFormat[article,incollection,misc]{title}{\sourcelink{#1}}
\newcommand{\stackscite}[1]{\begingroup\def\stackstag{#1}\cite[Tag~#1]{Stacks}\endgroup}

\let\le\leqslant
\let\ge\geqslant

\let\phi\varphi
\let\theta\vartheta
\let\epsilon\varepsilon

\let\longto\longrightarrow
\let\into\hookrightarrow
\let\onto\twoheadrightarrow

\newcommand{\BC}{{\mathbb{C}}}

\newcommand{\BF}{{\mathbb{F}}}
\newcommand{\BG}{{\mathbb{G}}}

\newcommand{\BP}{{\mathbb{P}}}
\newcommand{\BQ}{{\mathbb{Q}}}

\newcommand{\BZ}{{\mathbb{Z}}}

\newcommand{\Fm}{{\mathfrak{m}}}

\newcommand{\CA}{{\cal A}}
\newcommand{\CB}{{\cal B}}
\newcommand{\CC}{{\cal C}}
\newcommand{\CD}{{\cal D}}

\newcommand{\CG}{{\cal G}}
\newcommand{\CH}{{\cal H}}
\newcommand{\CI}{{\cal I}}
\newcommand{\CJ}{{\cal J}}

\newcommand{\CL}{{\cal L}}
\newcommand{\CM}{{\cal M}}
\newcommand{\CN}{{\cal N}}
\newcommand{\CO}{{\cal O}}
\newcommand{\CP}{{\cal P}}

\newcommand{\CT}{{\cal T}}

\newcommand{\CW}{{\cal W}}
\newcommand{\CX}{{\cal X}}
\newcommand{\CY}{{\cal Y}}

\newcommand{\op}{\operatorname}

\def\Frob{\mathop{\rm Frob}\nolimits}
\def\Gal{\mathop{\rm Gal}\nolimits}
\def\Hom{\mathop{\rm Hom}\nolimits}
\def\Spec{\mathop{\rm Spec}\nolimits}
\def\diag{\mathop{\rm diag}\nolimits}
\def\ord{\mathop{\rm ord}\nolimits}
\def\rank{\mathop{\rm rank}\nolimits}
\def\PGL{\mathop{\rm PGL}\nolimits}
\def\et{{\rm \acute{e}t}}

\DeclareSymbolFont{cyrillic}{OT2}{wncyr}{m}{n}
\DeclareMathSymbol{\Sha}{\mathord}{cyrillic}{88} 
\ifdefined\pdfglyphtounicode
  \pdfglyphtounicode{tfm:wncyr10/X}{0428} 
\fi
\DeclareMathOperator{\Jac}{Jac}

\DeclareMathOperator{\coker}{coker}
\DeclareMathOperator{\Res}{Res}
\DeclareMathOperator{\Br}{Br}

\newtheorem{Thm}{Theorem}[section]
\newtheorem{Prop}[Thm]{Proposition}
\newtheorem{PropDef}[Thm]{Proposition-Definition}
\newtheorem{Lem}[Thm]{Lemma}
\newtheorem{Cor}[Thm]{Corollary}
\newtheorem{Def}[Thm]{Definition}
\newtheorem{Rem}[Thm]{Remark}
\numberwithin{Thm}{subsection}
\renewcommand{\theThm}{\ifnum\value{subsection}>0 \thesubsection
  \else\thesection\fi.\arabic{Thm}}
\makeatletter
\let\c@equation\c@Thm

\makeatother

\def\qed{{\hskip0pt\unskip\unskip\nobreak\hfil\penalty50
\hskip1em\hbox{}\nobreak\hfil
{$\square$}
\parfillskip=0pt\finalhyphendemerits=0
\par}\medskip}

\newenvironment{Proof}{\noindent{\bf Proof.}\ }{\qed}

\newenvironment{Proofof}[1]{\noindent{\bf Proof of #1.}\ }{\qed}

\title{\vspace{-3.9\baselineskip}The Parity Conjecture \\ for semistable genus-$2$ Jacobians\vspace{-0.5\baselineskip}}
\author{%
  \begin{minipage}{.3\hsize}
    Tim Gehrunger\\[6pt]
    \small Department of Mathematics \\
    ETH Z\"urich\\
    8092 Z\"urich\\
    Switzerland \\
    tim.gehrunger@math.ethz.ch
  \end{minipage}%
}
\hypersetup{
  pdftitle={The Parity Conjecture for semistable genus-2 Jacobians},
  pdfauthor={Tim Gehrunger}
}
\date{}

\begin{document}
\maketitle
\vspace{-1.85\baselineskip}

\begin{abstract}
Consider a semistable curve $C$ of genus $2$ over a number field $F$ and let $A$ denote its Jacobian. Dokchitser and Maistret proved the parity conjecture for $A$ assuming finiteness of the Tate--Shafarevich group and good ordinary reduction of $C$ at all places above $2$. Reinterpreting one of their local formulas in terms of a Brauer class, we remove the second assumption. Combined with the recently established finiteness of Tate--Shafarevich groups, this gives the parity conjecture for $A$. As a corollary, we obtain the parity conjecture for every semistable principally polarized abelian surface over a number field.
\end{abstract}

{\renewcommand{\thefootnote}{}
}

\section{Introduction}\label{sec:status}

Let $F$ be a number field and let $A/F$ be an abelian variety. The parity conjecture predicts
$$
	(-1)^{\rank_{\BZ} A(F)} = w(A/F),
$$
where $w(A/F)$ denotes the global root number of~$A$. Now let $A$ be the Jacobian of a semistable curve $C$ of genus $2$ over~$F$. Put $M:=F(A[2])$. Dokchitser and Maistret \cite[Thm.~1.2]{Dok2023} proved the following theorem assuming that the $2$-, $3$- and $5$-primary parts of the Tate--Shafarevich group $\Sha_{A/M}$ are finite and that $C$ has good ordinary reduction at every place above~$2$. The first assumption follows from a recent theorem of OpenAI \cite[Thm.~1.1]{OpenAISha2026}. We remove the second.

\begin{Thm}\label{thm:main}
	Let $F$ be any number field and let $C/F$ be a smooth projective geometrically connected curve of genus $2$ which is semistable at every finite place. Let $A=\Jac(C)$ with its canonical principal polarization. Then
	$$
		(-1)^{\rank_{\BZ}A(F)} = {w(A/F)}.
	$$
\end{Thm}
Moreover, Theorem~\ref{thm:main}, together with \cite[Thm.~1.2]{Dok2023} and \cite[Thm.~1.1]{OpenAISha2026}, directly yields:
\begin{Cor}\label{cor:surfaces}
	The parity conjecture holds for every semistable principally polarized abelian surface over a number field.
\end{Cor}

\paragraph{AI acknowledgment.}
The proof of Theorem~\ref{thm:main} under the above finiteness assumption was first obtained on September 25, 2026, using an updated version of ProofCouncil \cite{ProofCouncil2026} during preparations for the third batch of the First Proof Project \cite{FirstProof2026}. I checked, simplified and revised the system’s 72-page output~\cite{ProofCouncilParity2026}. Codex and Claude Code were also used to assist with drafting and revising this manuscript. The ProofCouncil run used \mbox{GPT-6} Astra as its author agent. The recorded cost of the API calls was \$341.74. These costs were covered by Swiss National Science Foundation grant 10009122, “Beyond Benchmark Scores: Analyzing AI Reasoning on Research-Level Mathematics”. Finally, I thank OpenAI for providing a free ChatGPT account through the ChatGPT for Academic Researchers program.
\par

\paragraph{Strategy:}
Let $K$ be a local field of characteristic $0$ and $D$ a semistable curve of genus~$2$ over $K$ with Jacobian $J$. A flag is a partition of the six Weierstrass points of $D$ into three pairs with one pair distinguished. We say that a flag is {rational} if the action of Galois preserves the partition and the distinguished pair. A \emph{$C_2D_4$ curve} is a curve $D$ together with a rational flag. Every $C_2D_4$ curve admits a Weierstrass equation of the form
$$
	y^2=c\,r(x)s(x)t(x),
$$
where the three quadratic factors $r,s,t\in \bar K[x]$ correspond to the three pairs of Weierstrass points. We call such an equation \emph{admissible} if $r,s,t$ are linearly independent over $\bar K$ and satisfy certain additional technical conditions which we specify in Section~\ref{sec:comparison}. Note that the latter can always be achieved by a change of coordinates.

For every admissible equation, Dokchitser and Maistret \cite[Conj.~1.14]{Dok2023} conjectured the local identity
\begin{equation*}
	w(J/K)=\lambda(D/K,\phi)E(D/K),\tag{$\ast$}\label{eq:intro-comparison}
\end{equation*}
where $\phi$ is the Richelot isogeny associated to the partition and $\lambda$ and $E$ are signs which we define in Section~\ref{sec:local}. We follow Dokchitser and Maistret in reducing Theorem~\ref{thm:main} to \eqref{eq:intro-comparison} over finite extensions of~$\BQ_2$. They proved the identity in odd residue characteristic and, above~$2$, for curves with good ordinary reduction \cite[Thm.~12.5]{Dok2023}. Our main local result removes the assumption of good ordinary reduction.

\begin{Thm}\label{cor:all-semistable-dyadic}
	Let $K$ be a finite extension of~$\BQ_2$. Then \eqref{eq:intro-comparison} holds for every admissible equation of a semistable $C_2D_4$ curve over~$K$.
\end{Thm}

To prove Theorem~\ref{cor:all-semistable-dyadic} we vary $D$ together with an auxiliary flag in what we call a \emph{Richelot family}. In this family good ordinary reduction is generic above~$2$. The new ingredient of this article is a Brauer class $\CB$ on an open subset of the base. Its evaluation vanishes precisely when \eqref{eq:intro-comparison} holds for this flag. We use the known cases of \eqref{eq:intro-comparison} to show that $\CB$ extends over the base at~$2$. Hence it evaluates to zero at every integral~point, since the Brauer group of the valuation ring of $K$ is trivial. We then return to the flag of~$D$ and use local constancy to obtain \eqref{eq:intro-comparison} for $D$ and hence Theorem~\ref{thm:main}.

\paragraph{Structure of the paper:}
In Section~\ref{sec:local} we define the signs $\lambda$ and $E$ and reduce Theorem~\ref{thm:main} to \eqref{eq:intro-comparison}. In Section~\ref{sec:graphs} we choose an auxiliary flag on $D$. In Section~\ref{sec:good-jacobian} we construct a Richelot family for $D$ and show that the corresponding isogeny doubles the monodromy form. In Section~\ref{sec:toric-boundary} we express $w(J/K)\lambda(D/K,\phi)$, up to a factor coming from the differentials, in terms of the double points of the two stable models. In Section~\ref{sec:extension} we construct $\CB$, prove that it extends and deduce \eqref{eq:intro-comparison} for the flag of~$D$. We conclude with the proofs of Theorem~\ref{thm:main} and Corollary~\ref{cor:surfaces}.

\paragraph{Relation to other work:}
The main input to this article is the work of Dokchitser and Maistret \cite[Thm.~12.5]{Dok2023}. We use their result in odd residue characteristic to extend $\CB$ over the generic fiber and their result for good ordinary reduction at~$2$ to extend it across the special fiber.

Assuming finiteness of $\Sha$ for Jacobians, Dokchitser, Green, Konstantinou and Morgan \cite[Thm.~1.1]{DGKM2025} express the parity of the rank of a Jacobian of arbitrary genus in terms of local signs. They reduce the comparison with root numbers to a product formula for twists \cite[Conj.~1.6 and Thm.~1.7]{DGKM2025}. For odd primes $p$, Morgan \cite[Thm.~1.2]{MorganLocal2025} proves this formula when the Jacobian is semistable and has good ordinary reduction at all places above~$p$.

If $F$ is totally real, Theorem~\ref{thm:main} also follows by combining the functional equation for $L(A/F,s)$ proved by Boxer, Calegari, Gee and Pilloni \cite[Thm.~9.3.1]{BCGP2021} with the rank formula of OpenAI \cite[Thm.~1.1]{OpenAIBSD2026}.

While I was completing this article, the anonymous author \texttt{constantterm} \cite{GLN2026} posted a proposed proof in Lean of the functional equation for abelian varieties over number fields. If this proof is correct, Theorem~\ref{thm:main} follows over any number field from the functional equation with sign $w(A/F)$ and the rank formula of OpenAI \cite[Thm.~1.1]{OpenAIBSD2026}.

\paragraph{Outlook:}
This project started as an attempt to prove the parity conjecture under the assumption that the Jacobian has good ordinary reduction at every place above~$2$ (but the curve itself may have bad reduction). Using the classification in my joint work with Richard Pink \cite{GP24} and my article \cite{G25}, one only needs to consider three additional cluster pictures. Playing around with ProofCouncil, I found that one can prove the conjecture much more directly, even for curves whose Jacobians do not have good reduction.
The only result of OpenAI used in our proof of Theorem~\ref{thm:main} is the finiteness of $\Sha$ \cite[Thm.~1.1]{OpenAISha2026}. I am currently writing an article summarizing what I found while pursuing the original approach.

\paragraph{Acknowledgments:} I want to thank Vladimir Dokchitser, Robert Nowak and Richard Pink for many helpful discussions while I was working on the original approach towards solving the parity conjecture. Furthermore, I thank Johannes Schmitt for encouraging me to understand and refine the AI-argument.

\section{Richelot isogenies and the local identity}\label{sec:local}

In this section let $K$ be a field of characteristic zero with algebraic closure $\bar K$. Let $D$ be a smooth projective geometrically connected curve of genus $2$ over $K$ and put $J:=\Jac(D)$. The group of geometric $2$-torsion points $J[2]:=J(\bar K)[2]$ is a $4$-dimensional vector space over~$\BF_2$.

\subsection{Richelot data}\label{subsec:richelot}

Let $P_1,\ldots,P_6$ be the Weierstrass points of~$D$. By Bruin and Doerksen \cite[\S4]{BruinDoerksen2011} the nonzero elements of $J[2]$ are precisely the divisor classes \mbox{$T_{ij}:=[P_i-P_j]$} with $i<j$, and the Weil pairing is given by
$$
	e_2(T_{ij},T_{kl})=(-1)^{\lvert\{i,j\}\cap\{k,l\}\rvert}.
$$
Thus two distinct nonzero elements of $J[2]$ are orthogonal if and only if the corresponding pairs are disjoint. If two such elements are orthogonal, their sum is orthogonal to both, so it corresponds to the remaining pair. It follows that the maximal isotropic subgroups $W$ of $J[2]$ correspond to partitions of the six Weierstrass points of $D$ into three pairs. Distinguishing one pair is equivalent to choosing a subgroup $N\subset W$ of order~$2$. We call $N\subset W$ a \emph{flag}.

We call a flag \emph{rational over~$K$} if both $N$ and $W$ are stable under $\Gal(\bar K/K)$. Equivalently, the Galois action preserves the partition and the distinguished pair. We call such a partition together with its distinguished pair a \emph{$C_2D_4$ structure} on~$D$ \cite[Definitions~1.6 and~1.11]{Dok2023}.

Since a permutation is determined by its action on unordered pairs, the Galois actions on the Weierstrass points and on $J[2]$ have the same kernel. The stabilizer of a flag in $S_6$ is isomorphic to $C_2\times D_4$ of order~$16$. Thus if $D$ admits a rational flag, the Galois image on $J[2]$ is a $2$-group. Conversely, a $2$-group fixes at least one of the $15\cdot3=45$ flags, since every orbit of length greater than one has even length.

\begin{Def}\label{def:c2d4-curve}
	A \emph{$C_2D_4$ curve} over $K$ is a curve $D$ of genus~$2$ over $K$ together with a rational flag $N\subset W\subset J[2]$.
\end{Def}

The canonical map $D\to\BP^1_K$ is a double cover ramified at the six Weierstrass points.
Every $C_2D_4$ curve $D$ thus admits a Weierstrass equation of the form
\begin{equation}
	y^2=c\,r(x)s(x)t(x),
	\label{eq:weierstrass}
\end{equation}
where $c\in K^\times$ and $r,s,t\in\bar K[x]$ are monic quadratic polynomials whose roots are the $x$-coordinates of the three pairs of Weierstrass points and such that $r$ corresponds to the distinguished pair. Thus $r\in K[x]$ and $\{s,t\}$ is Galois-stable.

We call the quotient map \mbox{$\phi\colon J\to J':=J/W$} the \emph{Richelot isogeny} associated to~$W$. Now let $\theta_J$ be the canonical principal polarization of $J$. Since $W$ is a maximal isotropic subgroup of~$J[2]$, we have that $2\theta_J$ descends to a principal polarization $\theta_{J'}$ of $J'$ by Milne \cite[Proposition 16.8 and Remark 16.9]{MilneAV}. We put $\psi:=\theta_J^{-1}\phi^\vee\theta_{J'}$. It follows from $\phi^\vee\theta_{J'}\phi=2\theta_J$ that
\begin{equation}
	\psi\phi=[2]_J,\qquad \phi\psi=[2]_{J'}.
	\label{eq:composition}
\end{equation}
We call $\phi$ \emph{nondegenerate} if $r,s,t$ are linearly independent over~$\bar K$. In this case $J'$ is the Jacobian of the Richelot dual $D'$ by \cite[\S2.2]{Dok2023}.

From now on, assume in addition that $K$ is a local field. We put $\mu(D/K)=-1$ if $D$ has no $K$-rational divisor of degree one and $1$ otherwise. For an isogeny $\rho:B\to B'$ of abelian varieties over $K$, we define
$$
	q_\rho(K):= \frac{|B'(K)/\rho B(K)|}{|B(K)[\rho]|}.
$$
If the Richelot isogeny $\phi$ is nondegenerate, we further put
\begin{equation}
	\lambda(D/K,\phi):=\mu(D/K)\mu(D'/K)(-1)^{\ord_2 q_\phi(K)}.
	\label{eq:lambda}
\end{equation}
Note that by \eqref{eq:composition} both $J(K)[\phi]$ and $J'(K)/\phi J(K)$ are killed by~$2$. Hence \eqref{eq:lambda} agrees with \cite[Definitions 1.7 and 2.3]{Dok2023}.

\subsection{Local comparison formula}\label{sec:comparison}

We now recall how Dokchitser and Maistret define the sign $E(D/K)$.

Given an equation of the form~\eqref{eq:weierstrass}, we first translate $x$ so that $r=x^2-d$ for some $d\in K^\times$. Write $s=x^2-p_2x+b_2$ and $t=x^2-p_3x+b_3$. Following \cite[Definitions~1.12 and~1.13]{Dok2023} we put $\ell_1:=p_2-p_3$ and, for $\{i,j\}=\{2,3\}$,
$$
	\begin{gathered}
		\Delta:=c\bigl(b_2p_3-b_3p_2-d\ell_1\bigr),\qquad \eta_1:=2(b_2+b_3)-p_2p_3,\\
		\delta_i:=p_i^2-4b_i,\qquad \eta_i:=p_i^2-2b_i-2d,\qquad \widehat\delta_i:=4\bigl((b_j+d)^2-dp_j^2\bigr).
	\end{gathered}
$$
We call $\phi$ \emph{degenerate} if $\Delta=0$, which is equivalent to $r,s,t$ being linearly dependent over~$\bar K$. Moreover, we define rational functions $u_i,v_i$ by
$$
	\renewcommand{\arraystretch}{1.1}
	\begin{array}{@{}r@{\quad}l@{\quad}l@{\quad}||@{\quad}r@{\quad}l@{\quad}l@{}}
		i & u_i & v_i & i & u_i & v_i \\ \cline{1-6}
		1 & \delta_2+\delta_3 & -\ell_1^2\delta_2\delta_3 & 7 & \eta_1 & -\delta_2\delta_3\Res(s,t) \\
		2 & \delta_2\eta_2+\delta_3\eta_3 & -\ell_1^2\eta_2\eta_3\delta_2\delta_3 & 8 & \Res(s,t)/\Delta^2 & -\ell_1/\Delta \\
		3 & \widehat\delta_2\eta_3+\widehat\delta_3\eta_2 & -\ell_1^2\eta_2\eta_3\widehat\delta_2\widehat\delta_3 & 9 & \ell_1^2 & -p_2p_3 \\
		4 & 4\bigl((b_2+d)(b_3+d)+dp_2p_3\bigr) & -d\widehat\delta_2\widehat\delta_3 & 10 & 2 & -\ell_1^2 \\
		5 & \eta_2\eta_3 & -\delta_2\delta_3\widehat\delta_2\widehat\delta_3 & 11 & \widehat\delta_2\widehat\delta_3 & -2 \\
		6 & c & d\delta_2\delta_3\widehat\delta_2\widehat\delta_3 & & &
	\end{array}
$$
and put $\CP:=\ell_1p_2p_3\,u_1\cdots u_5$. Interchanging $s$ and $t$ negates $\ell_1$ and $\Delta$ and fixes all $u_i,v_i$. Hence for a rational flag $\Delta\CP$ and the $u_i,v_i$ lie in $K$ whenever they are defined.

\begin{Def}\label{def:admissible}
	An equation of the form~\eqref{eq:weierstrass} is called \emph{admissible} if $\Delta\CP\ne0$. A $C_2D_4$ curve is called \emph{admissible} if it admits such an equation.
\end{Def}

By \cite[Lemma~11.17 and Remark~11.18]{Dok2023} we can always choose coordinates such that $\CP\ne0$, and the vanishing of $\Delta$ is independent of this choice. Thus $D$ is admissible if and only if $\phi$ is nondegenerate.

For an admissible equation of~$D$ we put
\begin{equation}
	E(D/K):=\prod_{i=1}^{11}(u_i,v_i)_K,\label{eq:Edefinition}
\end{equation}
where $(\cdot,\cdot)_K$ denotes the quadratic Hilbert symbol. Only $u_7=\eta_1$ can vanish, in which case we omit the seventh factor.

In \cite[Conj.~1.14]{Dok2023} Dokchitser and Maistret conjecture that
\begin{equation}
	w(J/K)=\lambda(D/K,\phi)E(D/K).
	\label{eq:comparison}
\end{equation}
For a fixed flag, we have that \eqref{eq:comparison} holds either for all admissible equations or for none by \cite[Thm.~12.1]{Dok2023}. Since $w(J/K)$ and $\lambda(D/K,\phi)$ are fixed, the conjecture implies that $E(D/K)$ is independent of the chosen admissible equation.

By \cite[Thm.~12.5]{Dok2023}, Equation \eqref{eq:comparison} holds for archimedean $K$, for $D$ with semistable reduction in odd residue characteristic and for $D$ with good ordinary reduction in residue characteristic~$2$.

\begin{Rem}\rm\label{rem:generic-flags}
	As functions of the roots and $c$, the $u_i,v_i$ are regular and invertible wherever $\Delta\CP\eta_1\ne0$. This follows from the table, since $d,\delta_i,\widehat\delta_i$ and $\Res(s,t)$ are products of differences of roots up to powers of~$2$.

	For each flag the condition $\Delta\CP\eta_1\ne0$ defines a nonempty open subset of the space of ordered sextuples of distinct roots. By relabeling the roots it suffices to consider one flag. The pairs $(-1,1)$, $(2,3)$ and $(4,5)$, with the first pair distinguished, give $\Delta=-42c$, $\eta_1=7$ and $\CP\ne0$. As this space is irreducible, the intersection of these $45$ open subsets is dense. Since the space dominates the moduli space of curves of genus~$2$, the geometric generic curve admits an equation satisfying the condition for all $45$ flags. In particular, every Richelot isogeny of its Jacobian is nondegenerate, since linear dependence of binary quadratics is invariant under changes of coordinate.
\end{Rem}

\begin{Prop}\label{prop:reduction}
	To prove Theorem~\ref{thm:main} it suffices to prove \eqref{eq:comparison} for every admissible equation of a semistable $C_2D_4$ curve over any finite extension of $\BQ_2$.
\end{Prop}
\begin{Proof}
	Put $M:=F(A[2])$. Since $\Sha_{A/M}$ is finite by \cite[Thm.~1.1]{OpenAISha2026}, it suffices by Dokchitser and Maistret \cite[Thm.~1.3]{Dok2023} to prove parity over $M^H$ for every $2$-subgroup $H\subset\Gal(M/F)$. Over $M^H$ the curve is still semistable and admits a rational flag by \S\ref{subsec:richelot}.

	If the corresponding isogeny is degenerate, we apply \cite[Thm.~13.2]{Dok2023}. Otherwise, by \cite[Lemma~11.17]{Dok2023} we can choose an admissible equation over a completion of $M^H$. Approximating the change of coordinates by one over $M^H$ preserves the nonvanishing conditions and thus gives an admissible equation over $M^H$. By \cite[Thm.~1.15]{Dok2023} it now suffices to prove \eqref{eq:comparison} at every place. For the places away from $2$ this is \cite[Thm.~12.5]{Dok2023}. In both cases the $2^\infty$-Selmer rank equals the rank since $\Sha_{A/M^H}$ is finite by \cite[Thm.~1.1]{OpenAISha2026}.
\end{Proof}

\section{Local indices and monodromy}\label{sec:graphs}

By Proposition~\ref{prop:reduction} it remains to show that $w(J/K)\lambda(D/K,\phi)E(D/K)=1$ in residue characteristic~$2$. Our goal is to vary $D$ in a Richelot family and construct a Brauer class on the base whose evaluation vanishes precisely when this product is one. Since $E(D/K)$ is already a product of Hilbert symbols by \eqref{eq:Edefinition}, we turn to $w(J/K)\lambda(D/K,\phi)$.

From now on let $p$ be a prime and let $K$ be a finite extension of~$\BQ_p$.
Let $R$ denote its valuation ring with maximal ideal $\Fm$ and residue field $k:=R/\Fm$. Moreover, let $v$ be the normalized valuation on $K$ and let $\pi$ be a uniformizer of~$R$. Finally, we put $f:=[k:\BF_p]$ and $|a|_K:=p^{-fv(a)}$.

For an abelian variety $B/K$ let $c(B/K)$ denote its Tamagawa number, which is the number of $k$-rational points of the component group of its N\'eron model. For an isogeny $\rho:B\to B'$ let $\alpha_{\rho}$ be the determinant of pullback on invariant N\'eron differentials, defined up to a unit. We recall the following formula of Schaefer \cite[Lemma~3.8]{Schaefer1996}.
\begin{Lem}\label{lem:localindex}
	For an isogeny $\rho:B\to B'$ of abelian varieties over~$K$, we have
	\begin{equation}
		q_{\rho}(K)=\frac{c(B'/K)}{c(B/K)}|\alpha_{\rho}|_{K}^{-1}.
		\label{eq:index}
	\end{equation}
	In particular, the factor arising from the differentials contributes $fv(\alpha_{\rho})$ to $\ord_2 q_{\rho}(K)$ for $p=2$ and zero for $p\ne2$.
\end{Lem}

In the semistable case we can compute both the Tamagawa number and the root number in terms of the reduction. To explain this, let $J/K$ be a semistable principally polarized abelian variety and let $\CJ^0$ denote the identity component of its N\'eron model. Since $J$ has semistable reduction, the special fiber $\CJ^0_k$ fits into an exact sequence
$$
	0\longto T\longto\CJ^0_k\longto J_{\rm ab}\longto0,
$$
where $T$ is a torus and $J_{\rm ab}$ an abelian variety over~$k$. Let
$$
	X:=\Hom_{\bar k}(T_{\bar k},\BG_{m,\bar k})
$$
denote the character lattice of $T$. Since $T_{\bar k}\cong\BG_{m,\bar k}^r$ for $r:=\dim T$, the group $X$ is free abelian of rank~$r$. Let $h$ denote the action of Frobenius on~$X$. Applying the formula of Dokchitser and Dokchitser \cite[Prop.~3.23]{DDReg2009} to the trivial representation
gives
\begin{equation}
	w(J/K)=(-1)^{t_{\rm sp}},\qquad t_{\rm sp}=\rank X^h.
	\label{eq:rootsemi}
\end{equation}
Here $t_{\rm sp}$ is the split toric rank of~$J$. Via the principal polarization, Grothendieck's monodromy pairing induces a symmetric bilinear form $Q$ on $X$ with values in~$\BZ$. We call $Q$ the \emph{monodromy form} and also write $Q$ for the induced map $X\to X^\vee:=\Hom(X,\BZ)$. By Grothendieck \cite[Exp.~IX, Thm.~11.5]{SGA7I} its cokernel is the geometric component group of the N\'eron model, compatibly with the action of Frobenius. Hence
\begin{equation}
	c(J/K)=|(\coker Q)^h|.\label{eq:tamagawa}
\end{equation}

Now let $D/K$ be a semistable curve of genus~$2$ and let $\Gamma$ denote the dual graph of the geometric special fiber of its stable model. Orient each edge $e$ of~$\Gamma$ arbitrarily and define the coefficient map
$$
	e^*\colon H_1(\Gamma,\BZ)\longto\BZ,\qquad \sum_{e'} a_{e'}e'\longmapsto a_e.
$$
The corresponding double point has \'etale local equation $xy=\pi^{n_e}$. We call $n_e$ its \emph{thickness}. For $J=\Jac(D)$ with its canonical principal polarization we have by \cite[Exp.~IX, 12.4 and~12.10]{SGA7I}
$$
	X=H_1(\Gamma,\BZ),\qquad Q=\sum_e n_e(e^*)^2.
$$
Thus $Q$ is the restriction of the diagonal form with entries $n_e$ to the cycles of~$\Gamma$. Note that $Q$ is independent of the chosen orientations.

Suppose now that $D$ admits a rational flag $N\subset W$. To compare the Tamagawa numbers in \eqref{eq:index} by means of \eqref{eq:tamagawa}, we would like to relate the monodromy forms of $J$ and $J/W$. The following lemma gives an auxiliary flag for which the closure of $W$ in $\CJ^0$ is finite flat. We can then take the quotient by this closure over $R$.

\begin{Lem}\label{lem:toric-adaptation}
	Let $J/K$ be a semistable principally polarized abelian surface of toric rank~$r$. Assume that $\Gal(K(J[2])/K)$ is a $2$-group.

	Then there exists a rational flag $N\subset W\subset J[2]$ which extends to a flag of finite flat subgroup schemes of $\CJ^0$ such that
	$$
		T[2]=
		\begin{cases}
			N_k & \text{if }r=1,\\
			W_k & \text{if }r=2.
		\end{cases}
	$$
	If $r=1$ and $p=2$, we may moreover require that $W_k/N_k$ be connected.
\end{Lem}
\begin{Proof}
	Let $\CG$ be the finite part of $\CJ^0[2]$, i.e.\ the open and closed subgroup which is finite over $R$ and contains the whole special fiber. By \cite[Exp.~IX, 2.2.3 and~5.1]{SGA7I} both $\CG$ and its toric subgroup $\CT$ are finite flat over $R$ and we have
	$$
		\CT_k=T[2],\qquad (\CG/\CT)_k=J_{\rm ab}[2],\qquad \dim_{\BF_2}\CT_K=r.
	$$
	Since the filtration of the $2$-adic Tate module is saturated, we can reduce it modulo~$2$, also for $p=2$ (see Conrad \cite[Lemma~5.4 and Thm.~5.5]{Conrad2011}). Thus Grothendieck's orthogonality theorem \cite[Exp.~IX, Thm.~5.2]{SGA7I} gives $\CG_K=\CT_K^\perp$ with respect to the Weil pairing.

	The closure of any subgroup of $\CG_K$ in $\CG$ is finite flat over~$R$, since its coordinate ring is a finite torsion-free $R$-module. Conversely, let $H$ be a finite subgroup scheme of $\CJ^0[2]$. Its intersection with the complement of $\CG$ is finite over $R$ and has empty special fiber. Thus $H\subset\CG$. For a Galois-stable maximal isotropic subgroup $W\subset J[2]$ we have $W=W^\perp$ and hence
	\begin{equation}\label{eq:adapted-flag}
		\text{$W$ has finite flat closure in $\CJ^0$} \quad\Longleftrightarrow\quad W\subset\CG_K \quad\Longleftrightarrow\quad \CT_K\subset W.
	\end{equation}
	In this case any Galois-stable line $N\subset W$ also has finite flat closure.

	A $2$-group acting on a nonzero finite-dimensional $\BF_2$-vector space fixes a line, since the number of lines is odd. Since $r+\dim J_{\rm ab}=\dim\CJ^0_k=2$, there are three cases.

	First, let $r=0$. Then $\CT_K=0$ and any rational flag will do. To obtain one, choose Galois-invariant lines $N$ in $J[2]$ and $W/N$ in $N^\perp/N$.

	Second, let $r=1$. Then $\CT_K$ is a line. We put $N:=\CT_K$ and choose a Galois-invariant line $L$ in $(\CG/\CT)_K=N^\perp/N$. If moreover $p=2$, the identity component of $J_{\rm ab}[2]$ has order $2$ or $4$, since $J_{\rm ab}$ is an elliptic curve. As $R$ is henselian, this component lifts to an open and closed subgroup of $\CG/\CT$. In this case we choose $L$ in the generic fiber of this subgroup. This is possible since the generic fiber is a nonzero Galois-stable subspace of $N^\perp/N$.

	The inverse image $W$ of $L$ in $N^\perp$ is maximal isotropic. Let $\CL$ be the closure of $L$ in $\CG/\CT$. Its inverse image in $\CG$ is finite flat and hence is the closure of~$W$. Thus $W_k/N_k=\CL_k \subset J_{\rm ab}[2]$ and $\CL_k$ is connected if $p=2$.

	Third, let $r=2$. Then $\CT_K=\CT_K^\perp$ and we take $W=\CT_K$ and any Galois-invariant line $N$ in~$W$.
\end{Proof}

Note that if a maximal isotropic subgroup $W\subset J[2]$ has finite flat closure in $\CJ^0$, then $T[2]\subset W_k$ by \eqref{eq:adapted-flag}. This does not require $\Gal(K(J[2])/K)$ to be a $2$-group.

\Needspace{8\baselineskip}
\section{Richelot families}\label{sec:good-jacobian}

Now assume that $p=2$ and let $D/K$ be a semistable curve of genus~$2$ admitting a rational flag. Put $J:=\Jac(D)$. By \S\ref{subsec:richelot} the group $\Gal(K(J[2])/K)$ is a $2$-group.

Our plan is to utilize the known case of parity for curves with good ordinary reduction, by varying $D$ together with an auxiliary flag $N\subset W$ as in Lemma~\ref{lem:toric-adaptation} in a family in which good ordinary reduction is generic above~$2$.

Since the Richelot dual also occurs in the definition of $\lambda$, we would like to vary both curves simultaneously. Furthermore, to compare their Tamagawa numbers, we require that the Richelot isogeny double the monodromy form.

In this section we construct such a family, which we will call a \emph{Richelot family for~$D$}.

\subsection{Torelli morphism}\label{subsec:torelli}

To recover the Richelot dual $D'$ from its generalized Jacobian we need a version of the Torelli theorem for stable curves. Let $\overline{\CM}_2$ and $\CA_2$ denote the moduli stacks over~$\BZ$ of stable curves of genus~$2$ and of principally polarized abelian surfaces, respectively.

Namikawa \cite[\S9, Thm.~8]{Namikawa1973} proved the following isomorphism for the coarse moduli spaces over~$\BC$. We need the corresponding statement for the stacks over~$\BZ$.

\begin{Lem}\label{lem:integral-toroidal-torelli}
	The Torelli morphism extends to an isomorphism $\tau$ of stacks
	\begin{equation}
		\overline{\CM}_2\simeq \overline{\CA}_2^{\rm Vor} \quad\hbox{over }\BZ,
		\label{eq:toroidal-torelli}
	\end{equation}
	where $\overline{\CA}_2^{\rm Vor}$ denotes the second Voronoi compactification of~$\CA_2$. Under this isomorphism the universal semiabelian scheme corresponds to the generalized Jacobian of the universal stable curve.
\end{Lem}

\begin{Proof}
	The first assertion is stated by van der Geer \cite[\S1, pp.~416--417]{vanderGeer2013}. Since $\overline{\CM}_2$ is normal by Deligne and Mumford \cite[Thm.~5.2]{DeligneMumford1969}, the second assertion follows from Stroh \cite[Thm.~1.1.2]{Stroh2010}, as the two semiabelian schemes agree over the dense open substack $\CM_2$ of smooth curves.
\end{Proof}

Recall that a stable curve is of \emph{compact type} if its geometric dual graph is a tree. For a semiabelian scheme we call the open subset of the base over which it is an abelian scheme the \emph{abelian locus}.

\begin{Cor}\label{lem:compact-torelli}
	The Torelli morphism identifies the locus of curves of compact type in $\overline{\CM}_2$ with $\CA_2$. Under this identification the locus of singular curves corresponds to the locus of products of elliptic curves with the product polarization.
\end{Cor}
\begin{Proof}
	The toric rank is the first Betti number of the dual graph and hence is zero precisely for curves of compact type. By the genus formula, a singular curve of compact type and genus~$2$ over an algebraically closed field consists of two elliptic curves meeting in one point. Its Jacobian carries the product polarization, whereas the theta divisor of a smooth curve of genus~$2$ is irreducible.
\end{Proof}

\subsection{Flags on the abelian locus}\label{subsec:iwahori}

Let $\CI$ denote the moduli stack over $\BZ_{(2)}$ of principally polarized abelian surfaces $\CA_0$ with Iwahori level structure at~$2$. Such a structure consists of a flag $\CN\subset\CW\subset\CA_0[2]$ of finite flat subgroup schemes of ranks $2$ and $4$ with $\CW$ isotropic for the Weil pairing.

We already know \eqref{eq:comparison} for curves with good ordinary reduction. We would thus like to make $\CI$ regular in such a way that the ordinary locus remains dense in the special fiber. For this we use a blowup due to de Jong \cite{deJong1993Iwahori}.

\begin{Lem}\label{lem:small-iwahori}
	Let $\widetilde{\CI}\longto\CI$ denote the blowup along the closure of the ordinary stratum of the special fiber on which both $\CN$ and $\CW/\CN$ are multiplicative. Then $\widetilde{\CI}$ is regular and its special fiber is reduced with normal crossings. The blowup is an isomorphism over the ordinary locus and has no exceptional divisors.

	On each irreducible component of the special fiber of $\widetilde{\CI}$ there is a dense open subset where $\CA_0$ is the Jacobian of a smooth ordinary curve of genus~$2$. The same holds after smooth base change to a scheme.
\end{Lem}

\begin{Proof}
	We may pass to $\BZ_2$ by faithfully flat descent and impose a full level-$3$ structure, since this gives a finite \'etale cover. By Tilouine \cite[\S2.1, Thm.~2 and pp.~793--794]{Tilouine2006} the ordinary locus is smooth and dense in the special fiber of~$\CI$. Moreover, the blowup is semistable and is an isomorphism over this locus.

	We may check the absence of exceptional divisors on a smooth cover. By Tilouine \cite[pp.~787--789, 791 and 793--794]{Tilouine2006} it suffices to consider the blowup of
	$$
		U:=\Spec \BZ_2[x,y,a,b,c]/(xy-2,ax+by+abc)
	$$
	along the ideal $I:=(x,b)$. Since $ax=-b(y+ac)$, we have $I=(b)$ wherever $a$ is invertible and $I=(x)$ wherever $y+ac$ is invertible. Thus the blowup is an isomorphism away from the line $x=y=a=b=0$. Moreover, as $I$ has two generators, the blowup is a closed subscheme of $\BP^1_U$. Hence the inverse image of the line has dimension at most 2 and thus codimension at least 2 in the 4-dimensional blowup.

	By the proof of \cite[Thm.~2, pp.~792--793]{Tilouine2006} forgetting the flag maps each irreducible component of the ordinary locus of $\CI$ onto the ordinary locus of $\CA_2$. The assertion about Jacobians now follows from Corollary~\ref{lem:compact-torelli}, since the products of elliptic curves form a proper closed subset. The assertions are preserved by smooth base change since smooth morphisms are open and blowups commute with flat base change.
\end{Proof}

\subsection{Flags near a stable curve}\label{subsec:boundary}

Fix an auxiliary flag $N\subset W$ as in Lemma~\ref{lem:toric-adaptation}, with $W_k/N_k$ connected if the toric rank is one.

Suppose first that $J$ has positive toric rank. In this case we do not need to blow up, since for our choice of flag the scheme of flags is already regular at the point in question.

\begin{Lem}\label{lem:flag-regularity}
	Assume that $J$ has positive toric rank. Let $\CH$ be smooth over $\BZ_{(2)}$ and let $G$ be a semiabelian scheme over $\CH$ which pulls back to $\CJ^0$ along a given $R$-point of $\CH$. Let $Y$ parametrize pairs of finite flat subgroup schemes $N\subset W\subset G[2]$ of ranks $2$ and $4$, respectively. By Lemma~\ref{lem:toric-adaptation} the chosen flag gives an $R$-point of $Y$. Let $y$ denote its reduction.
Then $Y$ is regular at $y$ and $Y\to\CH$ is quasi-finite at $y$.
\end{Lem}

\begin{Proof}
	Since $G[2]\to\CH$ is separated and quasi-finite, it is quasi-affine by Zariski's main theorem. Thus the relative Hilbert schemes of $2$ and $4$ points on $G[2]$ exist and are locally of finite type by the Stacks Project \stackscite{0B9A} and \stackscite{0B96}. The subgroup and inclusion conditions cut out $Y$ as a closed subscheme of their product, since the universal subschemes are finite locally free.

	Let $y_0$ be the image of $y$ in $\CH$ and put $d:=\dim\CO_{\CH,y_0}$. Over the abelian locus in characteristic zero the flag scheme is finite \'etale. Let $Z$ be the closure of the component of this cover containing our $K$-point. Then $y\in Z$ and $Z$ dominates a component of $\CH$ with finite extension of function fields. Since $\kappa(y)$ and $\kappa(y_0)$ are finite, the dimension formula \stackscite{02JU} gives $\dim\CO_{Y,y}\ge\dim\CO_{Z,y}=d$.

	We work in the geometric fiber over $y_0$. A subgroup of multiplicative type is rigid, i.e.\ it has no nontrivial first-order deformation, since the Cartier dual of a first-order deformation is still \'etale and the dual quotient map is determined by its reduction. In toric rank two the entire flag is therefore rigid, since $W_k=T[2]$.

	In toric rank one $N_k=T[2]$ is rigid, so only $W_k/N_k$ can vary in $G_k[2]/N_k=J_{\rm ab}[2]$. As a divisor on the elliptic curve $J_{\rm ab}$, any such subgroup is of the form $[0]+[Q]$ for a unique section $Q$ of $J_{\rm ab}[2]$. In particular, subtracting the zero section leaves a divisor of degree one by \stackscite{0B9F}, also over the dual numbers. A finite flat scheme of degree one is isomorphic to the base, so this divisor is the image of a section. Thus there are only finitely many choices over $\bar k$ and the relative tangent space at $y$ injects into the tangent space of $J_{\rm ab}$ at $Q$.

	Hence $Y\to\CH$ is quasi-finite at $y$ and the relative tangent space has dimension at most one. Let $\Fm$ be the maximal ideal of $\CO_{Y,y}$. By smoothness of $\CH$ we may choose local parameters $2,t_2,\ldots,t_d$ at $y_0$. Their images together with at most one further element span $\Fm/\Fm^2$.

	Suppose that we need this extra generator. We claim that we can then omit $2$. In this case the toric rank is one and $W_k/N_k$ is not multiplicative. As it is connected by our choice of flag, it is isomorphic to $\alpha_2$. By Tate and Oort \cite[p.~1]{TateOort1970} the parameters $a,b$ of $W/N$ therefore lie in $\Fm$ and satisfy $ab=2$. Thus $2\in\Fm^2$. In either case $\dim_{\kappa(y)}\Fm/\Fm^2\le d\le\dim\CO_{Y,y}$ and $Y$ is regular at $y$.
\end{Proof}

\Needspace{6\baselineskip}
We can now vary $D$ together with the chosen flag. If $J$ has toric rank zero, we use the blowup of Lemma~\ref{lem:small-iwahori}. Otherwise we apply Lemma~\ref{lem:flag-regularity}.

\begin{Lem}\label{lem:adapted-boundary-chart}
	There exist a regular integral affine scheme $S$, flat and of finite type over $\BZ_{(2)}$, a stable curve $\CD_0$ of genus~$2$ over $S$ and a point $P\in S(R)$ with the following properties.
	\begin{enumerate}[(a)]
		\item\label{it:boundary-base} The scheme $S_{\BZ_2}$ is regular. The generic fiber $S_\BQ$ is smooth and the morphism $S\to\overline{\CM}_2$ given by $\CD_0$ is dominant. On a dense open subset of the special fiber, the scheme $S$ is smooth over $\BZ_{(2)}$ and $\CD_0$ is smooth and ordinary.
		\item\label{it:boundary-flag} Let $G_0$ denote the generalized Jacobian of $\CD_0$. There is a flag $N\subset W\subset G_0[2]$ of finite flat subgroup schemes of ranks $2$ and $4$ with $W$ isotropic for the Weil pairing on the abelian locus. The pullback of $\CD_0$ along $P$ is the stable model of $D$ and the flag pulls back to the closures of the chosen subgroups.
	\end{enumerate}
\end{Lem}

\begin{Proof}
	Let $\CD$ be the stable model of $D$ over $R$ and let $\omega$ denote its relative dualizing sheaf. By Deligne and Mumford \cite[Thm.~1.2 and its corollary]{DeligneMumford1969} the $R$-module $H^0(\CD,\omega^{\otimes 3})$ is free of rank~$5$. Choosing a basis gives an embedding $\CD\into\BP^4_R$.

	Let $\CH$ be the scheme over $\BZ_{(2)}$ parametrizing stable curves of genus~$2$ with such an embedding. By \cite[p.~78 and Cor.~1.7]{DeligneMumford1969} the map which forgets the embedding is a smooth $\PGL_5$-presentation of $\overline{\CM}_2$. Our choice of basis gives a point of $\CH(R)$. Let $\CD_0$ denote the universal curve over $\CH$ and put $G_0:=\op{Pic}^0_{\CD_0/\CH}$. Since $J$ has semistable reduction by \cite[Thm.~2.4]{DeligneMumford1969}, the two semiabelian schemes $G_{0,R}$ and $\CJ^0$ are canonically isomorphic by \cite[Thm.~1.1.2]{Stroh2010}. Thus by Lemma~\ref{lem:toric-adaptation} the chosen flag extends to $G_{0,R}[2]$.

	Let $y_0\in\CH$ be the image of the closed point of $\Spec R$. First, assume that $J$ has toric rank zero. Then $y_0$ lies in the locus of curves of compact type. By Corollary~\ref{lem:compact-torelli} the scheme of isotropic flags over this locus is obtained from $\CI$ by smooth base change. The flag over $R$ is isotropic since it is so on the generic fiber. By properness the resulting $R$-point of the flag scheme lifts to the pullback of the blowup of Lemma~\ref{lem:small-iwahori}, which is an isomorphism in characteristic~zero.

	Second, assume that $J$ has positive toric rank. We apply Lemma~\ref{lem:flag-regularity} to $G_0$ and the chosen $R$-point of $\CH$. We may therefore shrink $Y$ to a regular integral neighborhood of $y$ which is quasi-finite over~$\CH$. We claim that $W$ is isotropic on the abelian locus. In characteristic zero this is an open and closed condition. Since it holds at the image of $\Spec K$, it holds at the generic point of $Y$ and hence, by flatness of $W$, on the whole abelian locus. Over the locus of curves of compact type in $\CH$, the scheme of isotropic flags is the pullback of $\CI$ by Corollary~\ref{lem:compact-torelli}. The abelian locus of $Y$ is therefore open in this scheme.

	Each component of the special fiber of $Y$ has dimension $\dim\CO_{\CH,y_0}-1$, since $2$ is a nonzero divisor on $Y$ and $\dim\CO_{Y,y}=\dim\CO_{\CH,y_0}$, and hence by quasi-finiteness dominates a component of the special fiber of~$\CH$. In particular it meets the locus of smooth curves by \cite[Cor.~1.9]{DeligneMumford1969}.

	In either case let $S$ be a regular integral affine neighborhood of the chosen point and $P$ the resulting $R$-point. Then $S$ is flat over $\BZ_{(2)}$ by dominance and $S_\BQ$ is smooth by regularity. The morphism to $\overline{\CM}_2$ is dominant since in characteristic zero the flags over smooth curves form a finite \'etale cover. By Lemma~\ref{lem:small-iwahori} in the first case and \cite[\S2.1, Thm.~2]{Tilouine2006} in the second, the scheme $S_{\BF_2}$ is smooth on a dense open subset where $\CD_0$ is smooth and ordinary. By flatness $S$ is smooth over $\BZ_{(2)}$ there. Moreover $S_{\BZ_2}$ is regular since the completion morphism $\BZ_{(2)}\to\BZ_2$ is regular. This proves~\eqref{it:boundary-base}, and~\eqref{it:boundary-flag} holds by construction.
\end{Proof}

It remains to construct the second curve. Observe that if $J/W$ is a product of elliptic curves with the product polarization, the second curve at $P$ must be singular even over $K$ by Corollary~\ref{lem:compact-torelli}.

\begin{samepage}
	\begin{Prop}\label{prop:target-curve}
		In the notation of Lemma~\ref{lem:adapted-boundary-chart} the quotient $G_2:=G_0/W$ is the generalized Jacobian of a generically smooth stable curve $\CD_2$ of genus~$2$ over $S$. The quotient map $\phi\colon G_0\longto G_2$ and the map $\psi\colon G_2\longto G_0$ induced by multiplication by~$2$ on $G_0$ satisfy \eqref{eq:composition}. On the abelian locus $\phi$ is a polarized $(2,2)$-isogeny and $\psi$ is its polarized dual. On every geometric fiber $\psi$ induces an isomorphism on the toric parts.
	\end{Prop}
\end{samepage}

\begin{Proof}
	We have that $G_0$ is locally quasi-projective over the normal base by Raynaud \cite[Ch.~VI, Corollaire 2.5]{RaynaudAmples1970}, so the quotient $G_2=G_0/W$ by the translation action of $W$ exists as a scheme by Gabriel \cite[Exp.~V, Th\'eor\`eme 4.1]{SGA3I}. It is flat by descent and its geometric fibers are semiabelian by isogeny. Multiplication by $2$ on $G_0$ factors through $\phi$, giving $\psi$. Since $\phi$ is faithfully flat, both identities in \eqref{eq:composition} follow.

	On the abelian locus let $\theta_0$ be the canonical principal polarization of $G_0$. Since $W$ is isotropic, we get that $2\theta_0$ descends to a principal polarization $\theta_2$ of $G_2$ also in residue characteristic~$2$, see \cite[Prop.~1.7]{deJong1993Iwahori} and \cite[Prop.~1.2.5.2]{Stroh2010}. As in \S\ref{subsec:richelot} we have $\psi=\theta_0^{-1}\phi^\vee\theta_2$.

	To apply Lemma~\ref{lem:integral-toroidal-torelli} we must extend the morphism to $\CA_2$ given by $G_2$ on the abelian locus to a morphism $S\to\overline{\CA}_2^{\rm Vor}$. For $G_0$ we already have such an extension, given by $\CD_0$.

	For $i=0,2$ let $X_i$ be the constructible sheaf of characters of the toric part of $G_i$ as in \cite[Thm.~1.1.3 and Prop.~1.3.4.1]{Stroh2010}. By Stroh \cite[Prop.~3.1.5.1]{Stroh2010} the morphism given by $G_i$ extends if and only if, \'etale locally on $S$, there is a surjection $\BZ^2\onto X_i$ such that the monodromy forms at all prime divisors pull back into a common closed Voronoi cone.

	We first check that $\psi^*\colon X_0\to X_2$ is an isomorphism on geometric stalks. For each nongeneric $z\in S$ take the completion of a discrete valuation ring dominating $\CO_{S,z}$ as in the Stacks Project \stackscite{00PH}.

	The generic point of this ring maps to the generic point of $S$, where $\CD_0$ is smooth. Thus, as in the proof of Lemma~\ref{lem:adapted-boundary-chart}, the pullback of $G_0$ is the identity component of the N\'eron model of its generic fiber. Since $W$ is finite flat and generically maximal isotropic, the observation after Lemma~\ref{lem:toric-adaptation} applies over this ring by \cite[Exp.~IX, Thm.~5.2]{SGA7I}. Thus the special fiber of $W$ contains $T[2]$, where $T$ denotes the toric part of the special fiber of $G_0$. Let $T'$ denote the corresponding torus for $G_2$. Since $W$ is killed by $2$, we have $\ker(\phi|_T)=T[2]$. Moreover, the Richelot isogeny $\phi$ maps $T$ onto $T'$ since $\phi\psi=[2]$ on $T'$. Thus $\phi$ identifies $T'$ with $T/T[2]$. Since $\psi\phi=[2]$ on $T$, the restriction of $\psi$ to $T'$ is the isomorphism $T/T[2]\to T$ induced by multiplication by~$2$. This proves the assertion, since we can check it after extending the residue field.

	Now let $Q_i$ be the divisor-valued monodromy form of $G_i$ with respect to $\theta_i$. For each prime divisor of $S$ the coefficient of this divisor in $Q_i(x,x')$ is the monodromy pairing of $x$ and $x'$ over the corresponding discrete valuation ring. By the construction of the pairing in \cite[pp.~269--270 and Prop.~1.3.4.1]{Stroh2010}, we have that $\phi^*$ is adjoint to the map on periods induced by $\phi$. Under the principal polarizations the latter is $\psi^*$, since $\phi^\vee=\theta_0\psi\theta_2^{-1}$. Thus for local sections $x,x'$ of $X_0$ we have by \eqref{eq:composition}
	$$
		Q_2(\psi^*x,\psi^*x')=Q_0(x,\phi^*\psi^*x')=2Q_0(x,x').
	$$

	Composing the surjection $\BZ^2\onto X_0$ with $\psi^*$ thus gives the required surjection onto $X_2$, since doubling a form preserves the cone. Hence the morphism given by $G_2$ extends as well. By \eqref{eq:toroidal-torelli} this gives the required curve $\CD_2$. By Lemma~\ref{lem:adapted-boundary-chart}\eqref{it:boundary-base} and Remark~\ref{rem:generic-flags} the Richelot isogeny at the geometric generic point is nondegenerate. Hence $\CD_2$ is generically smooth.
\end{Proof}

For $P\in S(R)$ we write $P_K\in S(K)$ and $\bar P\in S(k)$ for its generic point and its reduction, respectively. We use the same notation over any $p$-adic field.

Note that both curves are generically smooth over $S$, but the fiber of $\CD_2$ at $P_K$ may be reducible.

\begin{samepage}
	\begin{Cor}\label{cor:double-monodromy}
		Let $\CD_0,\CD_2$ be as in Proposition~\ref{prop:target-curve}. Let $P$ be an integral point of $S$ such that both curves are smooth at $P_K$. Then the pullbacks of $G_0$ and $G_2$ are the identity components of the respective N\'eron models. The map $\psi^*\colon X_0\to X_2$ on the character lattices of the tori in their special fibers is an isomorphism. Under this identification the monodromy forms satisfy
		\begin{equation}
			Q_2=2Q_0.\label{eq:double-monodromy}
		\end{equation}
		For some odd integer $m$ the scheme $S$, the two curves and the maps $\phi,\psi$ are defined over $\BZ[1/m]$ and the same assertions hold at all such integral points above primes $p\nmid m$.
	\end{Cor}
\end{samepage}

\begin{Proof}
	The first assertion follows as in the proof of Lemma~\ref{lem:adapted-boundary-chart}. By Proposition~\ref{prop:target-curve}, the morphism $\psi$ induces an isomorphism on the toric parts of the special fibers. By Morgan \cite[\S4.2.1, after~(4.6)]{MorganLocal2025} the maps $\phi^*$ and $\psi^*$ are adjoint for Grothendieck's monodromy pairings. In other words, the diagram
	$$
		\begin{array}{ccc}
			X_2 & \xrightarrow{\quad Q_2\quad} & X_2^\vee \\
			\llap{$\scriptstyle\phi^*\, $}\Bigg\downarrow && \Bigg\downarrow\rlap{$\,\scriptstyle(\psi^*)^\vee$} \\
			X_0 & \xrightarrow{\quad Q_0\quad} & X_0^\vee
		\end{array}
	$$
	commutes. Composing with $\psi^*\colon X_0\to X_2$ and using $\phi^*\psi^*=[2]^*=2$ gives \eqref{eq:double-monodromy}.

	By finite presentation all the data descend to $\BZ[1/m]$ for some odd integer $m$. As $W$ remains finite flat and generically maximal isotropic, the same argument applies.
\end{Proof}

\Needspace{8\baselineskip}
\begin{Def}\label{def:richelot-family}
	Let $\CD_0,\CD_2$ be stable curves of genus~$2$ over a scheme $S$ with generalized Jacobians $G_0,G_2$. Together with a point $P\in S(R)$ and a flag $N\subset W\subset G_0[2]$ they form a \emph{Richelot family for~$D$} if they satisfy the conditions of Lemma~\ref{lem:adapted-boundary-chart} and Proposition~\ref{prop:target-curve}. In particular, the pullback of $\CD_0$ along $P$ is the stable model of $D$ and $G_2=G_0/W$. We call $N\subset W$ the \emph{auxiliary flag} of the family.
\end{Def}

\Needspace{6\baselineskip}
\begin{Cor}\label{cor:richelot-family}
	Let $p=2$ and let $D/K$ be a semistable curve of genus~$2$ admitting a rational flag. Then there exists a Richelot family for~$D$.
\end{Cor}
\begin{Proof}
	Choose a flag $N\subset W$ as in Lemma~\ref{lem:toric-adaptation}, with $W_k/N_k$ connected in toric rank one. Lemma~\ref{lem:adapted-boundary-chart} and Proposition~\ref{prop:target-curve} then give $\CD_0$ and $\CD_2$, respectively.
\end{Proof}

To prove Theorem~\ref{cor:all-semistable-dyadic} we need only one such family for each $C_2D_4$ curve $D$. Its auxiliary flag at $P_K$ need not coincide with the flag of~$D$.

\section{Contribution of the double points}\label{sec:toric-boundary}

We again allow $p$ to be an arbitrary prime and keep the notation of Section~\ref{sec:graphs}. Let $h$ denote Frobenius over $k$.

Furthermore, let $D/K$ be a semistable $C_2D_4$ curve with nondegenerate Richelot isogeny $\phi$ and let $D'$ be its Richelot dual. By \cite[Thm.~2.4]{DeligneMumford1969} it suffices to check semistability of $D'$ on its Jacobian. This follows from the semistability of $\Jac(D)$ by \cite[Prop.~4.1]{Conrad2011}.
We show that if $\phi$ doubles the monodromy form, the contribution of the root number, the Tamagawa numbers and $\mu(D/K)\mu(D'/K)$ to \eqref{eq:comparison} can be read off from the double points of the two stable models.

We first associate a sign $\sigma(D)$ to $D$. The definition and the next three lemmas apply to any semistable curve of genus~$2$. Let $\Gamma$ denote the dual graph of the geometric special fiber of the stable model of $D$. The double point corresponding to an edge $e$ has \'etale local equation $xy=\pi^{n_e}$. Since Frobenius preserves the thickness, we may put $n_O:=n_e$ for any edge $e$ in the Frobenius orbit $O$.

We call $O$ \emph{negative} if $h^{|O|}$ interchanges the two branches at one, and hence every, point of $O$. Let $\sigma_O=-1$ in this case and $\sigma_O=1$ otherwise. Let $j$ denote the number of negative orbits $O$ for which $n_O$ is odd. We put
$$
	\sigma(D):=(-1)^j=\prod_O \sigma_O^{n_O}.
$$
As $D$ has genus $2$, the graph $\Gamma$ has at most two vertices. If there are two, they are joined by one or three edges, which we call \emph{joining edges}. If Frobenius exchanges the two vertices, then an orbit of joining edges is negative if and only if its cardinality is odd. Hence the number of such negative orbits is odd.

\begin{Lem}\label{lem:fixed-component}
	We have $\mu(D/K)=-1$ if and only if the dual graph has two vertices interchanged by Frobenius and $n_O$ is odd for every negative orbit $O$ of joining edges.
\end{Lem}
\begin{Proof}
	By Poonen and Stoll \cite[Remark~1 after Lemma~16]{PoonenStoll1999} $\mu(D/K)=-1$ if and only if the lengths of the Frobenius orbits of components of the geometric special fiber of the minimal regular model have a common divisor greater than one, since all multiplicities are one.

	If Frobenius fixes a vertex, one of these lengths is one and hence $\mu(D/K)=1$. Now assume that Frobenius exchanges the two vertices. Then the two corresponding components form an orbit of length two, so $\mu(D/K)=-1$ if and only if all orbits have even length.

	Resolving a double point of thickness $n_O$ inserts a chain of $n_O-1$ components by \cite[pp.~84--85]{DeligneMumford1969}. If $|O|$ is even, all these components have even orbit length. If $|O|$ is odd, then $O$ consists of joining edges and $h^{|O|}$ reverses the chain. All components of the chain have orbit length $2|O|$ except for the middle one, which exists precisely when $n_O$ is even and has orbit length $|O|$.
\end{Proof}

To compare the two Tamagawa numbers it is convenient to pass to coinvariants under Frobenius. We use a subscript $h$ to denote coinvariants, i.e.\ the quotient by the image of $h-1$.
Let $X$ and $Q$ denote the toric character lattice and the monodromy form of $\Jac(D)$ as in Section~\ref{sec:graphs}. Thus $X=H_1(\Gamma,\BZ)$ and $Q$ is the restriction of $\diag(n_e)$ to $X$. Since $Q$ is Frobenius-equivariant, it induces a homomorphism on coinvariants
$$
	Q_h\colon X_h\longto (X^\vee)_h,\qquad [x]\longmapsto [Q(x,-)].
$$
We put $I:=\op{im}(Q_h)$. Replacing $Q$ by $2Q$ replaces $I$ by $2I$. Since the invariants and coinvariants of a finite abelian group under Frobenius have the same order, it follows from \eqref{eq:tamagawa} that doubling $Q$ multiplies the Tamagawa number by $[I:2I]$. The free part of $I$ contributes a factor $2^{t_{\rm sp}}$ to this index and hence exactly the sign $w(\Jac(D)/K)$ to \eqref{eq:lambda} by \eqref{eq:rootsemi}. To compute $[I:2I]$ we need the rank of $I$ and the order of $I[2]$. We begin with the latter.

Let $V$ be the $\BF_2$-vector space with basis indexed by the negative orbits, equipped with the usual scalar product. Let $P_{\rm odd}:=\diag(n_O\bmod 2)$ be the projection onto the coordinates for which $n_O$ is odd. Finally, let $u\in V$ be the sum of the basis vectors corresponding to negative orbits of joining edges. Thus $u=0$ if Frobenius fixes every vertex and $u\cdot u=1$ otherwise.

\begin{Lem}\label{lem:node-torsion}
	The $2$-primary torsion of $I$ is killed by $2$ and
	$$
		I[2]\cong\op{im}\bigl(u^\perp \xrightarrow{P_{\rm odd}} V\longto V/\langle u\rangle\bigr).
	$$
\end{Lem}
\begin{Proof}
	We work over $\BZ_{(2)}$. Let $\Lambda$ be the free module on the edges of the dual graph. Choose an orientation of each edge, orienting all joining edges in the same direction. Frobenius acts on $\Lambda$ by signed permutations. By Section~\ref{sec:graphs} the map $Q$ is the composite
	$$
		X\into \Lambda\xrightarrow{\diag(n_e)} \Lambda^\vee\onto X^\vee .
	$$
	If there is only one vertex, we get $X=\Lambda$. Otherwise $X$ is the kernel of the map $\Lambda\to\BZ_{(2)}$ which sums the coefficients of the joining edges. Here $h$ acts on $\BZ_{(2)}$ by the sign of its permutation of the two vertices. Since the number of joining edges is odd, sending $1$ to their average gives an $h$-equivariant section. Hence the first and last maps remain split after taking coinvariants. Since $Q$ is nondegenerate, we have that $Q_h$ is an isomorphism over $\BQ$. Hence the torsion in $I$ is the image of the torsion in~$X_h$.

	In $\Lambda_h$ each orbit $O$ contributes one generator $a_O$ with the single relation $(1-\sigma_O)a_O=0$, since $h^{|O|}$ acts on each oriented edge in $O$ by $\sigma_O$. The same holds for $(\Lambda^\vee)_h$. The torsion in either module is therefore naturally identified with $V$. In particular the torsion in $I$ is killed by~$2$. On $V$ the middle map is $P_{\rm odd}$.

	If Frobenius fixes every vertex, then every negative orbit consists of loops. Thus the first and last maps induce isomorphisms on torsion and the assertion follows since $u=0$.

	Now assume that Frobenius exchanges the two vertices. On torsion the sum of the joining coefficients is the scalar product with $u$, since the coinvariants of the sign representation are $\BF_2$. Dually, we have that $1$ maps to the sum of the coefficient maps of the joining edges. In $(\Lambda^\vee)_h$ the terms of each orbit alternate in sign, so only the orbits of odd length contribute, giving $u$. Thus $X_h[2]$ and $(X^\vee)_h[2]$ identify with $u^\perp$ and $V/\langle u\rangle$, respectively, as desired.
\end{Proof}

\begin{Lem}\label{lem:single-node}
	We have
	$$
		\sigma(D)=\mu(D/K)(-1)^{\dim_{\BF_2}I[2]}.
	$$
\end{Lem}
\begin{Proof}
	Recall that $j$ counts the negative orbits of odd thickness. Thus $j=\rank P_{\rm odd}$. By Lemma~\ref{lem:fixed-component} we have $\mu(D/K)=-1$ if and only if $u\ne0$ and $P_{\rm odd}u=u$. By Lemma~\ref{lem:node-torsion} the dimension of $I[2]$ is the rank of the map $u^\perp\to V/\langle u\rangle$ induced by $P_{\rm odd}$. If $u=0$, this rank is $j$.

	If $P_{\rm odd}u\ne u$, some basis vector in the support of $u$ is killed by $P_{\rm odd}$. Adding this vector changes the scalar product with $u$ without changing the image under $P_{\rm odd}$. Hence $P_{\rm odd}(u^\perp)=P_{\rm odd}(V)$. Since $u\notin P_{\rm odd}(V)$, the image has dimension~$j$.

	If $u\ne0$ and $P_{\rm odd}u=u$, then $P_{\rm odd}(u^\perp)=P_{\rm odd}(V)\cap u^\perp$ has dimension $j-1$, and the quotient map is injective on it since $u\cdot u=1$. This proves the assertion.
\end{Proof}

\begin{Cor}\label{cor:boundary-sign}
	Let $J$ and $J'$ denote the Jacobians of $D$ and $D'$, respectively. Assume that there is a Frobenius-equivariant identification of their toric character lattices under which the monodromy forms are $Q$ and $2Q$, respectively. Then
	$$
		w(J/K)(-1)^{\ord_2(c(J'/K)/c(J/K))}\mu(D/K)\mu(D'/K) =\sigma(D)\sigma(D').
	$$
\end{Cor}
\begin{Proof}
	Let $X$ be the common character lattice and let $I$ be as above for $D$. The corresponding group for $D'$ is $2I$. On a finite abelian group the kernel and cokernel of $h-1$ have the same order. By \eqref{eq:tamagawa} and right exactness of coinvariants we obtain
	$$
		c(J/K)=|(\coker Q)^h|=[(X^\vee)_h:I],\qquad c(J'/K)=|(\coker(2Q))^h|=[(X^\vee)_h:2I].
	$$
	Since $I$ has finite index in $(X^\vee)_h$, we have $\rank I=\rank X^h=t_{\rm sp}$ by duality, as $\Hom((X^\vee)_h,\BZ)=X^h$. On the torsion subgroup of $I$, multiplication by $2$ has kernel $I[2]$, so its cokernel has order $|I[2]|$ as well. Thus
	$$
		\frac{c(J'/K)}{c(J/K)}=[I:2I]=2^{t_{\rm sp}}|I[2]|.
	$$
	Since $w(J/K)=(-1)^{t_{\rm sp}}$ by \eqref{eq:rootsemi}, the left hand side is $\mu(D/K)\mu(D'/K)(-1)^{\dim_{\BF_2} I[2]}$. By Lemma~\ref{lem:node-torsion} we have $(2I)[2]=0$. The assertion now follows from Lemma~\ref{lem:single-node} applied to $D$ and $D'$.
\end{Proof}

For a Richelot family over $S$ and an integral point of $S$ as in Corollary~\ref{cor:double-monodromy} we have $Q_2=2Q_0$. Thus by \eqref{eq:lambda}, \eqref{eq:index} and Corollary~\ref{cor:boundary-sign} the local formula \eqref{eq:comparison} amounts to showing that
$$
	\sigma(D)\sigma(D')\cdot(-1)^{\ord_2(|\alpha_\phi|_K^{-1})}\cdot E(D/K)=1.
$$
We would like to express each factor as the sign of a Brauer class. We begin with $\sigma(D)\sigma(D')$.

Write $\Br(X):=H^2_\et(X,\BG_m)_{\rm tors}$ additively. Let $\op{inv}_K\colon\Br(K)\to\BQ/\BZ$ denote the local invariant map. For $\beta\in\Br(K)[2]$ we call $(-1)^{2\op{inv}_K\beta}$ its \emph{sign}. In particular, the sign of the quaternion class $(a,b)$ is the Hilbert symbol $(a,b)_K$.

Furthermore, let $L/K$ be a finite extension and let $\chi$ be an unramified character of $\Gal(\bar L/L)$ with values in $\{0,\tfrac12\}\subset\BQ/\BZ$. Let $v_L$ denote the normalized valuation on $L$. For $a\in L^\times$ the cyclic class $(\chi,a)$ in $\Br(L)[2]$ satisfies
\begin{equation}
	\op{inv}_{K}\op{Cor}_{L/K}(\chi,a) =\op{inv}_{L}(\chi,a)=v_{L}(a)\chi(\Frob_{L})
	\label{eq:unram-core}
\end{equation}
by local class field theory (see Milne \cite[Ch.~I, \S1, (1.1b) and Example 1.6(a),(b)]{MilneADT}).

Consider for instance a $k$-rational double point of thickness $n$ whose branches are interchanged by Frobenius. It contributes $(-1)^n$ to $\sigma(D)$. By \eqref{eq:unram-core} this is the sign of $(\chi,\pi^n)$ for the nontrivial unramified quadratic character $\chi$ of $K$. In a family the parameter $q$ in the local equation $xy=q$ takes the place of $\pi^n$.

\begin{Lem}\label{lem:relative-boundary-class}
	Consider a Richelot family with base $S$, point $P$ and curves $\CD_0,\CD_2$. Let $S^\circ$ denote the open subset where both curves are smooth. After replacing $S$ by a pointed \'etale neighborhood of $\bar P$, there exists a class $\CC_\partial\in\Br(S^\circ)[2]$ such that for every $x\in S(R)$ with $x_K\in S^\circ(K)$ the sign of $\CC_\partial(x_K)$ is $\sigma(D)\sigma(D')$, where $D,D'$ are the fibers of $\CD_0,\CD_2$ at $x_K$. For some odd integer $m$ the curves and the class $\CC_\partial$ are defined over $\BZ[1/m]$ and the same assertion holds for all $p\nmid m$.
\end{Lem}

\begin{Proof}
	We first work over the henselization of $S$ at $\bar P$. To treat all the double points at once we construct a finite \'etale scheme over this base on which we can choose $q$. Let $Z$ be the disjoint union of the relative singular loci of $\CD_0$ and $\CD_2$. It is finite by properness and quasi-finiteness. Its special fiber is finite \'etale and hence lifts by \stackscite{04GK} to a finite \'etale scheme $\Sigma$ over the henselization. Since the local factors of $Z$ are henselian, the identification of special fibers lifts uniquely to a morphism $Z\to\Sigma$.

	Over the strict henselization $Z$ splits into one piece for each double point. In the \'etale local equation $xy=q$ of \stackscite{0CBY} the relative singular locus is given by $x=y=0$ and thus maps isomorphically onto $V(q)$ in the base. Since the generic curves are smooth, each such $q$ is nonzero in the regular local ring of the base. Thus $Z$ is an effective Cartier divisor on $\Sigma$, necessarily principal since $\Sigma$ is semilocal. We write $Z=V(q)$.

	The two branches at each double point define a finite \'etale double cover of $V(q)$. To construct it, take the projectivized normal cone of the tautological section of $(\CD_0\amalg\CD_2)\times_S Z\to Z$. Since $q=0$ on $Z$, this is \'etale locally $\op{Proj}_Z(\CO_Z[X,Y]/(XY))$, the disjoint union of two copies of $Z$, even if $Z$ is nonreduced. Each local factor of $\Sigma$ and its quotient by $(q)$ are henselian with the same residue field. Thus by \stackscite{04GK} the cover extends uniquely up to isomorphism to a double cover of $\Sigma$. Let $\chi$ be the corresponding quadratic character.

	By finite presentation these data, including the identifications of the singular loci and the branch covers, descend to a pointed \'etale neighborhood of $\bar P$ and spread out after inverting finitely many odd primes. On $\Sigma^\circ:=\Sigma\times_S S^\circ$ the function $q$ is a unit. We put
	$$
		\CC_\partial:=\op{Cor}_{\Sigma^\circ/S^\circ}(\chi,q) \quad\text{on }S^\circ,
	$$
	with the convention that $\CC_\partial=0$ if $\Sigma$ is empty. The cyclic class is defined also in residue characteristic $2$, since the double cover is \'etale.

	Pulling $\Sigma$ back along $x$ gives a disjoint union of spectra of valuation rings of finite unramified extensions $L/K$. The factors on which $q$ is a unit contribute trivially. The others correspond to the Frobenius orbits $O$ of double points above $\bar x$. On the factor corresponding to $O$ we have $v_L(q)=n_O$ since the local equation is $xy=q$ up to a unit. Moreover, we have $[L:K]=|O|$, so $\Frob_L$ acts on the two branches as $h^{|O|}$. Hence $(-1)^{2\chi(\Frob_L)}=\sigma_O$. By base change for corestriction and \eqref{eq:unram-core} its contribution is $\sigma_O^{n_O}$. Taking the product gives $\sigma(D)\sigma(D')$.
\end{Proof}

\section{Extending the Brauer class}\label{sec:extension}

We now return to the proof of Theorem~\ref{thm:main}. By Proposition~\ref{prop:reduction} it suffices to prove Theorem~\ref{cor:all-semistable-dyadic}. For this let $p=2$ and let $D/K$ be an admissible semistable $C_2D_4$ curve. We have to show that
$$
	w(J/K)=\lambda(D/K,\phi)E(D/K)
$$
for every admissible equation of $D$.
We first work with the auxiliary flag of a Richelot family for $D$ over~$S$. Our plan is the following:

Lemma~\ref{lem:relative-boundary-class} gives us a Brauer class $\CC_\partial$ accounting for the double points. On a dense open subset of $S_\BQ$ we will add two more classes, one for the differentials and one for $E$. We will show that for an $R$-point of $S$ with generic point in this open subset, we get that \eqref{eq:comparison} holds if and only if the sum evaluates to zero. It therefore suffices to extend the sum to $S_{\BZ_2}$, since $\Br(R)=0$.

\medskip
The following lemma explains why we also considered odd primes. We will use \eqref{eq:comparison} at these primes to extend the sum over the generic fiber. To extend it across the special fiber at~$2$ it then suffices to consider points reducing to the dense open subset of Lemma~\ref{lem:adapted-boundary-chart}\eqref{it:boundary-base}, where $\CD_0$ is smooth and ordinary.

\begin{Lem}\label{lem:horizontal-test}\label{lem:vertical-test}
	Let $m$ be an odd positive integer and let $\CX$ be an integral scheme of finite type over $\BZ[1/m]$ with smooth generic fiber $X$. Assume that $\CX_{\BZ_2}$ is regular and flat over $\BZ_2$ and that $\CX$ is smooth over $\BZ[1/m]$ at the points of a dense open subset $V$ of $\CX_{\BF_2}$. Let $U\subset X$ be a dense open subset and let $\beta\in\Br(U)[2]$.

	Then $\beta$ extends to $\CX_{\BZ_2}$ if the following two conditions hold.
	\begin{enumerate}[(a)]
		\item\label{it:extension-odd} For all but finitely many odd primes $p$ we have $\beta(P_{\BQ_p})=0$ for every $P\in\CX(\BZ_p)$ with $P_{\BQ_p}\in U(\BQ_p)$.
		\item\label{it:extension-two} For every finite extension $K/\BQ_2$ we have $\beta(P_K)=0$ for every $P\in\CX(R)$ with $P_K\in U(K)$ and $\bar P\in V$.
	\end{enumerate}
\end{Lem}
\begin{Proof}
	We first use \eqref{it:extension-odd} to extend $\beta$ to the whole generic fiber. As the assertion is local on $\CX$, we may assume that $\CX$ is affine. If $\beta$ did not extend to $X$, a theorem of Harari as stated by Colliot-Th\'el\`ene and Skorobogatov \cite[Thm.~13.4.1]{CTS2021} would give infinitely many primes $p$ for which there exists $P\in\CX(\BZ_p)$ with $P_{\BQ_p}\in U(\BQ_p)$ and $\beta(P_{\BQ_p})\ne0$. This contradicts \eqref{it:extension-odd}.

	By the purity theorem of \v{C}esnavi\v{c}ius \cite[Thm.~1.2]{Cesnavicius2019} it remains to extend $\beta$ over the local rings at the generic points of the special fiber of $\CX_{\BZ_2}$.

	Let $\xi$ be the generic point of an irreducible component $Y$ of $\CX_{\BF_2}$. Since $\xi$ has codimension one in $\CX_{\BZ_2}$, the only point of the generic fiber specializing to $\xi$ is the generic point of the component through $\xi$. This point belongs to $U_{\BQ_2}$. Thus we can choose a smooth integral open neighborhood of $\xi$ with special fiber contained in $Y\cap V$ and generic fiber contained in $U_{\BQ_2}$.

	To apply Bright and Newton \cite[Thm.~A(1) and Cor.~3.7]{BrightNewton2023} we need both fibers to be geometrically integral. For this we pass to an unramified extension and shrink once more. Let $k_1$ be the algebraic closure of $\BF_2$ in $\kappa(Y)$ and let $K_1/\BQ_2$ be the unramified extension with residue field $k_1$. After base change to $\CO_{K_1}$ the multiplication map $\kappa(Y)\otimes_{\BF_2}k_1\to\kappa(Y)$ gives a point $\xi_1$ above $\xi$ with residue field $\kappa(Y)$. Shrinking about $\xi_1$, we obtain a smooth integral scheme $\CY$ whose special fiber is geometrically integral over $k_1$ with function field $\kappa(Y)$. Here we use that $k_1$ is perfect and algebraically closed in $\kappa(Y)$. To see that the generic fiber of $\CY$ is geometrically integral as well, let $L$ be a finite extension of $K_1$ in the function field of $\CY$. The valuation at $\xi_1$ takes the value $1$ on $2$, so its restrictions to $L$ and $K_1$ both have value group $\BZ$. Moreover, the residue field of $L$ lies in $\kappa(Y)$ and hence equals $k_1$. Thus the ramification index and residue degree are both one, so $L=K_1$.

	By \eqref{it:extension-two} we have $\beta(P_L)=0$ for every finite extension $L/K_1$ and every $P\in\CY(\CO_L)$. Thus the result of Bright and Newton gives an extension of the pullback of $\beta$ to $\CY$.

	It remains to descend this extension to $A:=\CO_{\CX_{\BZ_2},\xi}$. The morphism $\CY\to\CX_{\BZ_2}$ gives an \'etale neighborhood of $\Spec A$ inducing an isomorphism over the closed point. By \'etale excision as in the Stacks Project \stackscite{0A4P} the restriction map on $H^3_{\{\xi\}}(\Spec A,\BG_m)$ is an isomorphism. The boundary of $\beta$ in this group vanishes after restriction, hence already over $A$. Finally, the localization sequence gives the desired extension.
\end{Proof}

\subsection{The Brauer class of a Richelot family}\label{subsec:prescribed}

We return to the curve $D$ and put $J:=\Jac(D)$. We choose a Richelot family for $D$ as in Corollary~\ref{cor:richelot-family} and use the notation of Definition~\ref{def:richelot-family}.

We replace $S$ by an integral affine \'etale neighborhood of $\bar P$ as in Lemma~\ref{lem:relative-boundary-class}. Since $R$ is henselian, the point $P$ lifts to this neighborhood.

We return to the factor in \eqref{eq:index} coming from the differentials. After shrinking to an affine open neighborhood of $\bar P$ we choose generators $\omega_0,\omega_2$ of the two line bundles of invariant differentials of top degree on $G_0,G_2$. Write $\phi^*\omega_2=\alpha\omega_0$. Since $\phi\psi=[2]$ and the relative dimension is two, we have $\alpha\psi^*\omega_0=4\omega_2$. Thus $\alpha$ is a unit on $S_\BQ$. At an integral point with both generic curves smooth, we get $v(\alpha)=v(\alpha_\phi)$ by Corollary~\ref{cor:double-monodromy}.

On a neighborhood of $P_K$ in $S_\BQ$ we choose a basis of the relative canonical differentials of $\CD_0$. This gives a double cover of the projective line. The trace-zero summand of the direct image of the structure sheaf has degree $-3$ on each fiber, since the branch divisor has degree six and multiplication identifies the square of this summand with the ideal of the branch divisor. After twisting by $\CO(3)$ it is thus pulled back from a line bundle on the base. After trivializing this line bundle, multiplication gives a map $\CO(-6)\to\CO$, i.e.\ a binary sextic $F_6$. Thus $\CD_0$ has an equation $Y^2=F_6(X,Z)$ on this neighborhood.

We would like to choose an equation which is admissible both for the flag of $D$ and for the auxiliary flag. At $P_K$ this may be impossible, since the Richelot isogeny for the auxiliary flag may be degenerate. We therefore proceed as follows. For a matrix $g\in\op{GL}_2(\BQ)$ we consider the equation
\begin{equation}
	y^2=F_6\bigl(g(z,1)^t\bigr),
	\label{eq:frames}
\end{equation}
where $g$ acts on column vectors. We choose $g$ with the following properties.
\begin{enumerate}[(a)]
	\item\label{it:frames-prescribed} At $P_K$ the equation \eqref{eq:frames} is admissible for the flag of $D$.
	\item\label{it:frames-generic} On a dense open subset $U\subset S_\BQ$ both curves are smooth, the polynomial in \eqref{eq:frames} has degree six and
	\begin{equation}
		\Delta\CP\eta_1\ne0 \quad\text{for every geometric flag}.
		\label{eq:generic-flags}
	\end{equation}
\end{enumerate}
Here we translate $z$ separately for each flag as in \S\ref{sec:comparison}.

To see that such a $g$ exists, note that by \cite[Rem.~6.2]{Dok2023} varying the projective coordinate gives all sextic equations of $D$ up to scaling $y$. Since $D$ is admissible, \eqref{it:frames-prescribed} defines a nonempty open subset of $\op{GL}_2$ over $K$. Likewise, \eqref{it:frames-generic} gives a nonempty open subset over the function field of $S$ by Lemma~\ref{lem:adapted-boundary-chart}\eqref{it:boundary-base} and Remark~\ref{rem:generic-flags}.

Over a common extension of these fields the two open subsets meet. Since $\op{GL}_2(\BQ)$ is Zariski dense in $\op{GL}_2$ over this field, we may take $g$ with rational entries. Having fixed $g$, we obtain $U$ by openness, checking \eqref{eq:generic-flags} on the finite \'etale cover ordering the roots.

We now associate a Brauer class on $U$ to the sign $E$. Recall from \S\ref{subsec:richelot} that the auxiliary flag determines a partition of the roots into three pairs, one of which is distinguished. By \eqref{eq:generic-flags} and Remark~\ref{rem:generic-flags} the $u_i,v_i$ of \S\ref{sec:comparison} are units on the cover ordering the roots. They are invariant under relabelings preserving the flag and hence descend to units on~$U$. We put
$$
	\beta_{\rm DM}:=\sum_{i=1}^{11}(u_i,v_i)\in\Br(U)[2].
$$
For any prime $p$ and any $x\in U(K)$ let $D_x,D'_x$ denote the fibers of $\CD_0,\CD_2$ at $x$. By Torelli $D'_x$ is the Richelot dual of $D_x$ for the auxiliary flag. By \eqref{eq:Edefinition} the sign of $\beta_{\rm DM}(x)$ is $E(D_x/K)$ for this flag.

For the contribution of the double points we have the class $\CC_\partial$ of Lemma~\ref{lem:relative-boundary-class}. It remains to account for the differentials. For this we add the quaternion class $(5,\alpha)$.

By finite presentation we may spread out $S$ and the above data over $\BZ[1/m]$ with $m$ odd. We take the schematic closure of the generic fiber so that the model is integral. We choose $m$ such that Corollary~\ref{cor:double-monodromy} and Lemma~\ref{lem:relative-boundary-class} apply for every $p\nmid m$.

\Needspace{11\baselineskip}
\begin{PropDef}\label{propdef:brauer-evaluation}
	We put
	\begin{equation}
		\CB:=\beta_{\rm DM}+\CC_\partial+(5,\alpha)\in\Br(U)[2].\label{eq:normalized-brauer}
	\end{equation}
	Assume that $p=2$ or $p\nmid 10m$ and let $x\in U(K)$ extend to an $R$-point of $S$. Let $\phi_x\colon J_x\to J'_x$ be the isogeny of Jacobians induced by the auxiliary flag. Then
	$$
		\CB(x)=0\quad\Longleftrightarrow\quad w(J_x/K)=\lambda(D_x/K,\phi_x)E(D_x/K).
	$$
\end{PropDef}
\begin{Proof}
	The curves $D_x,D'_x$ are semistable.

	Write $\alpha$ for $\alpha(x)$. If $p$ is odd, then $p\ne5$ and $\alpha\mid4$, so both $5$ and $\alpha$ are units. Thus $(5,\alpha)_K=1$. If $p=2$, the quadratic character of $\BQ_2$ associated to $5$ is unramified. Its restriction to $K$ takes the value $f/2$ on $\Frob_K$. Hence $(5,\alpha)_K=(-1)^{fv(\alpha)}$ by \eqref{eq:unram-core}. In both cases we obtain
	$$
		(5,\alpha)_K=(-1)^{\ord_2(|\alpha|_K^{-1})}.
	$$

	By Corollary~\ref{cor:double-monodromy} the monodromy forms of $J_x$ and $J'_x$ are $Q$ and $2Q$ under the identification of their character lattices. Thus Corollary~\ref{cor:boundary-sign} and Lemma~\ref{lem:relative-boundary-class} give
	$$
		(-1)^{2\op{inv}_K\CC_\partial(x)} =\sigma(D_x)\sigma(D'_x) =w(J_x/K)(-1)^{\ord_2\frac{c(J'_x/K)}{c(J_x/K)}} \mu(D_x/K)\mu(D'_x/K).
	$$
	Combining the three signs in \eqref{eq:normalized-brauer} and using \eqref{eq:index} and \eqref{eq:lambda}, we obtain
	$$
		(-1)^{2\op{inv}_K\CB(x)} =w(J_x/K)\lambda(D_x/K,\phi_x)E(D_x/K).
	$$
	Since $\op{inv}_K$ identifies $\Br(K)[2]$ with $\{0,\tfrac12\}\subset\BQ/\BZ$, the left hand side is $1$ if and only if $\CB(x)=0$. The right hand side is $1$ if and only if \eqref{eq:comparison} holds for the auxiliary flag.
\end{Proof}

\Needspace{6\baselineskip}
\begin{Prop}\label{prop:comparison-propagation}
	The class $\CB$ extends over $S_{\BZ_2}$. In particular, for every finite extension $K/\BQ_2$ and every $R$-point of $S$ with generic point in $U$, the equation \eqref{eq:frames} satisfies \eqref{eq:comparison} for the auxiliary flag $N\subset W$.
\end{Prop}
\begin{Proof}
	We apply Lemma~\ref{lem:horizontal-test}. By Proposition-Definition~\ref{propdef:brauer-evaluation} it suffices to check \eqref{eq:comparison} for the auxiliary flag at the points in \eqref{it:extension-odd} and \eqref{it:extension-two}. For $p\nmid 10m$ the formula holds by \cite[Thm.~12.5]{Dok2023}, giving \eqref{it:extension-odd}. For $p=2$ the same theorem gives \eqref{it:extension-two} with $V$ the dense open subset of Lemma~\ref{lem:adapted-boundary-chart}\eqref{it:boundary-base}, since $D_x$ has good ordinary reduction whenever the point reduces to $V$. Hence $\CB$ extends over $S_{\BZ_2}$.

	Now let $p=2$ and let $x\in U(K)$ extend to an $R$-point of $S$. Then $\CB(x)$ lies in the image of $\Br(R)\to\Br(K)$. Since $\Br(R)=0$, we have $\CB(x)=0$ and the assertion follows from Proposition-Definition~\ref{propdef:brauer-evaluation}.
\end{Proof}

\subsection{Proving the parity conjecture}\label{subsec:local-invariances}

Proposition~\ref{prop:comparison-propagation} applies at $R$-points of $S$ with generic point in $U$. The auxiliary flag may differ from the flag of $D$ and $P_K$ need not lie in $U$. We therefore first change the flag on nearby curves and only then pass to $D$.

We imposed \eqref{eq:generic-flags} for every geometric flag so that on $U$ we can change the flag while keeping the same equation.

\begin{Lem}\label{lem:all-matchings}
	Let $p$ be any prime and let $y^2=F(x)$ be a sextic equation of a curve $D/K$ of genus~$2$ satisfying \eqref{eq:generic-flags}. If \eqref{eq:comparison} holds for one rational flag on $D$, then it holds for every rational flag on~$D$.
\end{Lem}
\begin{Proof}
	By \eqref{eq:generic-flags} the equation is admissible for every rational flag. Put $J:=\Jac(D)$. We first compare two distinct rational flags in $J[2]$ which have either the line or the plane in common.

	If they have the same plane, the two lines correspond to two Galois-stable pairs of roots. Hence the third pair is also Galois-stable and \cite[Thm.~12.3(1)]{Dok2023} applies. If they have the same line, they have the same distinguished pair. Thus Galois preserves two distinct partitions of the four remaining roots into pairs, hence all three. Its action on these four roots therefore factors through the Klein four group of double transpositions, so \cite[Thm.~12.3(2)]{Dok2023} applies.

	It remains to pass from any rational flag $N\subset W$ to any other rational flag $N'\subset W'$ by changing only the line or only the plane at each step. If $N\subset W'$, we may pass from one to the other via $N\subset W'$. Otherwise $W'$ is not contained in $N^\perp$, since this would imply $N\subset (W')^\perp=W'$. Thus $L:=W'\cap N^\perp$ is a Galois-stable line. Then $N+L$ is maximal isotropic. We may thus pass successively through the rational flags $N\subset N+L$, $L\subset N+L$ and $L\subset W'$.
\end{Proof}

\noindent{\bf Proof of Theorem~\ref{cor:all-semistable-dyadic}.}\space
We use the notation of \S\ref{subsec:prescribed}. By \cite[Thm.~12.1]{Dok2023} it suffices to prove \eqref{eq:comparison} for the admissible equation \eqref{eq:frames} at $P_K$ with the flag of~$D$. If $P_K$ lies in $U$, the assertion follows at once from Proposition~\ref{prop:comparison-propagation} and Lemma~\ref{lem:all-matchings}. In general we approximate $P_K$ by points of $U$.\looseness=-1

Since $S_\BQ$ is smooth, we can choose \'etale coordinates near $P_K$. By the inverse function theorem these identify a neighborhood of $P_K$ with an open subset of $K^{\dim S_\BQ}$. As $U$ is dense, the image of its complement has smaller dimension and hence contains no open ball. Thus there are points $x\in U(K)$ arbitrarily close to $P_K$. All sufficiently close points extend to $R$-points of $S$, since $S$ is affine and $R$ is open in $K$. By Hensel's lemma, in a splitting field of the sextic at $P_K$, each of its six roots has a unique nearby root of the perturbed sextic at $x$. By uniqueness the bijection is Galois-equivariant. We can therefore transport the flag of $D$ to $D_x$.

By Proposition~\ref{prop:comparison-propagation} the formula \eqref{eq:comparison} holds at $x$ for the auxiliary flag, hence by Lemma~\ref{lem:all-matchings} also for the transported flag. After translating as in \S\ref{sec:comparison}, the labeled roots and the leading coefficient are still arbitrarily close to those at $P_K$. Thus \cite[Lemma~11.19(ii)]{Dok2023} gives \eqref{eq:comparison} at $P_K$ for the flag of~$D$, even if $\eta_1=0$ there.\qed

\begin{Proofof}{Theorem~\ref{thm:main}}
	This follows from Proposition~\ref{prop:reduction} and Theorem~\ref{cor:all-semistable-dyadic}.
\end{Proofof}

\begin{Proofof}{Corollary~\ref{cor:surfaces}}
	Let $F$ be a number field and let $A/F$ be a semistable principally polarized abelian surface. Put $M:=F(A[2])$. If $A$ is the Jacobian of a curve $C/F$ of genus~$2$, then $C$ is semistable by Deligne and Mumford \cite[Thm.~2.4]{DeligneMumford1969}. Thus Theorem~\ref{thm:main} applies. Otherwise the assertion follows from Dokchitser and Maistret \cite[Thm.~1.2]{Dok2023}, since $\Sha_{A/M}$ is finite by \cite[Thm.~1.1]{OpenAISha2026}.
\end{Proofof}

\printbibliography
\end{document}